\documentclass[11pt]{amsart}
\usepackage[english]{babel}
\usepackage{amssymb, amsmath, mathrsfs, mathtools, amsfonts, amsthm, amscd, yfonts}
\usepackage{latexsym}
\usepackage{indentfirst}
\usepackage{amsxtra}
\usepackage{amssymb}
\usepackage{url}
\usepackage{amsmath}

\usepackage{comment}
\usepackage{cancel}

\usepackage{xcolor}

\def\gpptr#1{\langle#1\rangle_{T^{\ptr}}}

\newtheorem{teo}{Theorem}
\newtheorem{defi}[teo]{Definition}
\newtheorem{rem}[teo]{Remark}
\newtheorem{Example}[teo]{Example}
\newtheorem{prop}[teo]{Proposition}
\newtheorem{lemma}[teo]{Lemma}
\newtheorem{coro}[teo]{Corollary}

 \DeclareMathOperator{\Id}{Id}

\DeclareMathOperator{\Tr}{Tr}
\DeclareMathOperator{\tr}{tr}
\DeclareMathOperator{\ptr}{ptr}

\def\gptr#1{\langle#1\rangle_{T^{\tr}}}
\newcommand{\idtr}[1]{\Id^{\tr}(#1)}
\newcommand{\idptr}[1]{\Id^{\ptr}(#1)}

\begin{document}
\title[Trace identities of upper triangular matrices]{Trace identities and structural properties of upper triangular matrix algebras}

\author{Antonio Ioppolo}
\address{Dipartimento di Ingegneria e Scienze dell'Informazione e Matematica, Universit\`a degli Studi dell'Aquila, Via Vetoio 1, 67100, L'Aquila, Italy}
\email{antonio.ioppolo@univaq.it}

\author{Elena Pascucci}
\address{CMUP, Departamento de Matemática, Faculdade de Ciências, Universidade do Porto, Rua do Campo Alegre 687, 4169-007, Porto, Portugal}
\email{elena.pascucci@fc.up.pt}

\thanks{A. Ioppolo was supported by “Progetti di Ateneo 2024” of University of L'Aquila and by GNSAGA-INDAM}

\thanks{E. Pascucci was partially supported  by GNSAGA-INDAM and by CMUP, member of LASI, which is financed by national funds through FCT -- Funda\c c\~ao para a Ci\^encia e a Tecnologia, I.P., under the projects with reference UID/00144/2025 and associated DOI given by https://doi.org/10.54499/UID/00144/2025}



\begin{abstract}
Trace identities were introduced by Procesi and Razmyslov in
connection with the invariant theory of \( n \times n \) matrices:
for the full matrix algebra with its usual trace, all of them
follow from the Cayley--Hamilton theorem. Much less is known for
other algebras, on which many different traces can be defined. In
this paper we study the trace identities of the algebra $UT_n$ of
\( n \times n \) upper triangular matrices over a field of
characteristic zero, endowed with an arbitrary trace.
We classify the traces on $UT_n$ up to
isomorphism and prove that any two distinct traces give rise
to incomparable trace $T$-ideals.
We show that pure trace identities do not detect the Jacobson
radical when the trace vanishes on it; in
particular, $UT_n$ and the algebra of diagonal matrices with the
same trace have the same pure trace identities.
Unlike the trace $T$-ideals, the ideals of
pure trace identities need not distinguish different traces
on $UT_n$.
We introduce the notion of weakly-degenerate trace and we prove
that, for such traces, every trace identity of $UT_n$ is the sum
of a consequence of pure trace identities and of a trace identity
which is a consequence of the commutator. For $n=2$ the
description is complete: for every trace on $UT_2$, we determine a
finite set of generators of the trace and of the pure trace
identities, and we compute the corresponding codimensions.
\end{abstract}

\maketitle

\section{\textbf{Introduction}}

A polynomial identity of an associative algebra $A$ is a
non-zero polynomial in non-commuting variables which vanishes under
all substitutions of elements of $A$. By Kemer's theorem
(\cite{Kemer}), which solves the Specht problem (\cite{Specht}),
the $T$-ideal of identities of any algebra is finitely generated in
characteristic zero; however, the generators of $T$-ideals are known in very few significant
cases, such as the Grassmann algebra (\cite{KrakowskiRegev1973}),
upper triangular matrix algebras (\cite{Malcev}) and the algebra
of $2\times 2$ matrices (\cite{Drensky1990}).
In particular, the set of identities of the algebra of
$n\times n$ matrices is still far from being completely described.

The picture changes if one allows a formal
trace to appear in the identities. Procesi and Razmyslov
(\cite{Procesi1976, Razmyslov1974}) proved that,
over a field of characteristic zero, all trace identities of the full matrix algebra of order $n$
endowed with the usual trace are consequences of a single
polynomial derived from the Cayley--Hamilton theorem;
moreover, by Procesi's embedding theorem (\cite{Procesi1987}), an
algebra with trace satisfying the formal Cayley--Hamilton
polynomial of degree $n$ (and $\tr(1)=n$) can be embedded in
$n\times n$ matrices over a commutative algebra, a statement which
fails for ordinary identities (\cite{Amitsur1970, Small1971}). We
refer to \cite{AljadeffGiambrunoProcesiRegev} for a comprehensive
account.

Throughout the paper, $F$ denotes a field of 
characteristic zero, and we consider scalar-valued traces, 
that is, $F$-linear maps $\tr\colon A\to F$ satisfying 
$\tr(ab)=\tr(ba)$ for all $a,b\in A$.
A distinctive feature of this setting is that one and the same
algebra may carry many different traces, and its trace identities
depend heavily on the chosen one. On $M_n(F)$ every trace is a
scalar multiple of the usual one, but on the algebra $D_n$ of
diagonal matrices, which is commutative, every linear map to $F$ is
a trace. The trace identities of $D_n$ with the usual trace were
described by Berele (\cite{Berele1996}), and those with an
arbitrary trace have been investigated in
\cite{IoppoloKoshlukovLaMattina2021,
IoppoloKoshlukovLaMattina2021book, IoppoloKoshlukovLaMattina2022}
(see also \cite{BereleCatoiu}); a complete description is
available, so far, only for small values of $n$.

This paper is devoted to the natural next case, namely the algebra
$UT_n$ of $n\times n$ upper triangular matrices: it carries the
same traces as $D_n$, but, for $n\geq 2$, it is 
non-commutative and it has a non-zero Jacobson radical. 
Upper triangular matrices also play a central role in PI-theory:
by a theorem of Kemer (\cite{Kemer1979}), $UT_2$ and the
infinite-dimensional Grassmann algebra generate the only two
varieties of almost polynomial growth, and upper block triangular
matrix algebras generate the minimal varieties of finite basic
rank of a given exponent (\cite{GiambrunoZaicev2003}; see also
\cite[Chapters 7 and 8]{GiambrunoZaicev}). In the setting of
algebras with trace, the trace identities of $UT_n$ with respect
to the usual trace were described by Berele (\cite{Berele1996}),
and $UT_2$ with zero trace is one of the algebras generating the
varieties of algebras with trace of almost polynomial growth
(\cite{IoppoloKoshlukovLaMattina2021}). 
For arbitrary $n$, we classify the traces on
$UT_n$ up to isomorphism and prove that distinct traces give
rise to incomparable $T^{\tr}$-ideals. We also establish
structural results relating the trace identities of $UT_n$
to those of $D_n$.
In the case of $UT_2$, we obtain a complete
description of both the trace and the pure trace identities for
every possible trace, together with explicit formulas for the
corresponding codimensions.

Every trace on $UT_n$ vanishes on the Jacobson radical
(Remark \ref{trace jacobson}). As a consequence, for $n\geq 2$,
every trace on $UT_n$ is degenerate, that is, the bilinear form
$(a,b)\mapsto\tr(ab)$ is degenerate
(Corollary \ref{degenerate UTn}). Exactly as for $D_n$,
the traces on $UT_n$ are the maps $t_{\alpha_1,\dots,\alpha_n}$
sending a matrix $a=(a_{ij})$ to
$\alpha_1a_{11}+\cdots+\alpha_na_{nn}$, with
$(\alpha_1,\dots,\alpha_n)\in F^n$ (Proposition \ref{all traces}).
However, the two algebras behave differently with respect to the
order of the scalars. On $D_n$, a permutation of the $\alpha_i$'s
yields an isomorphic algebra with trace. On $UT_n$, on the
contrary, different $n$-tuples always give non-isomorphic algebras
with trace (Proposition \ref{permutation not iso}).
Moreover, distinct $n$-tuples give rise to
incomparable $T^{\tr}$-ideals
(Theorem \ref{trace parameters}).

Reversing the order is a special case. The algebras
$(UT_n,t_{\alpha_1,\dots,\alpha_n})$ and
$(UT_n,t_{\alpha_n,\dots,\alpha_1})$ are antiisomorphic
(Proposition \ref{antiismo sigma utn}). As a consequence, they
satisfy the same symmetric multilinear trace identities
(Theorem \ref{thm sym}).
However, by Theorem \ref{trace parameters},
they satisfy the same trace identities if and only if
$\alpha_i=\alpha_{n+1-i}$ for every $i$.

Pure trace identities, that is, trace identities in
which every variable appears inside a trace, are not affected by the
order of the scalars. More generally, they do not detect the
Jacobson radical. Indeed, if $A=B+J$ is a 
Wedderburn--Malcev decomposition and the trace vanishes on $J$, 
then $A$ and $B$ have the same pure trace identities 
(Proposition \ref{ptr radical}). In particular, $UT_n$
and $D_n$, endowed with the same trace, have the same pure trace
identities (Corollary \ref{pure trace Dn UTn}).

The degeneracy of the traces on $UT_n$ suggests considering a
weaker notion. We say that a trace vanishing on the Jacobson
radical is \emph{weakly non-degenerate} if $\tr(ab)=0$, for all
$b$, implies that $a$ belongs to the radical; otherwise, we call
it \emph{weakly-degenerate} (Definition \ref{weakly def}). On
$UT_n$, the trace $t_{\alpha_1,\dots,\alpha_n}$ is weakly
non-degenerate if and only if all the $\alpha_i$'s are non-zero
(Proposition \ref{wd lemma}).

For weakly non-degenerate traces, the pure trace identities of
$UT_n$ are determined by the trace identities of $D_n$
(Proposition \ref{prop 22}). Moreover, if the $\alpha_i$'s are not
all equal, $UT_n$ satisfies no multilinear trace identity of
degree $n$ other than the consequences of the commutator
$[x_1,x_2]$ (Theorem \ref{degree n}). This is in contrast with the
usual trace, for which the Cayley--Hamilton polynomial is a trace
identity of degree $n$. The assumption that the $\alpha_i$'s are
non-zero cannot be removed, as shown by an explicit example (see
the example after Theorem \ref{degree n}). When all the
$\alpha_i$'s are equal and non-zero, the trace 
is a non-zero multiple of the usual one,
and the trace identities of $UT_n$ can be deduced from Berele's
description (Theorem \ref{traces utn alpha}).

For weakly-degenerate traces, that is, when some $\alpha_i$ is
zero, every trace identity of $UT_n$ is the sum of a consequence
of pure trace identities and of a trace identity which is a
consequence of the commutator (Theorem \ref{th 7}). We also 
relate the trace identities of $(UT_{n+1},t_{\alpha_1,\dots,\alpha_n,0})$, 
with $\alpha_1,\dots,\alpha_n$ non-zero, to those of
$(D_n,t_{\alpha_1,\dots,\alpha_n})$ (Theorem \ref{trace n+1}).

For $UT_2$, we exhibit, for every trace, a finite 
set of generators of the trace identities and of the pure trace 
identities. We also give an explicit basis of the
space of multilinear trace polynomials modulo the identities. This
allows us to compute the trace and the pure trace codimensions
$c_n^{\tr}$ and $c_n^{\ptr}$, that is, the dimensions of the spaces
of multilinear trace and pure trace polynomials in $n$ variables
modulo the identities. The results are collected in
Table \ref{table UT2}.

Recall that, for every finite-dimensional algebra whose trace
vanishes on the Jacobson radical, the limits $\exp^{\tr}$ and
$\exp^{\ptr}$ of the $n$-th roots of these codimensions 
exist and are integers, and, over an algebraically closed field,
they can be computed from the Wedderburn--Malcev
decomposition of the algebra (\cite{GiambrunoIoppoloLaMattina2022};
see Section \ref{preliminaries}). This is the analogue of the
Amitsur conjecture; in the same paper, the algebras with trace
exponent at most $2$ are characterized (see also
\cite{Berele2021, BereleCatoiu} for other classical results of
PI-theory extended to algebras with trace). Our codimensions allow
us to recover the exponents of $UT_2$, in accordance with this
general description.

Two features of these results are worth pointing out. First,
for $\alpha\neq0$, the
antiisomorphic algebras $(UT_2,t_{\alpha,0})$ and
$(UT_2,t_{0,\alpha})$ have the same codimensions and the same pure
trace identities,
although their $T^{\tr}$-ideals are incomparable
(see Theorems \ref{trace parameters}, \ref{trace alpha 0}
and \ref{trace 0 alpha}).
Second, the trace exponent of $UT_2$ equals $2$ for every trace,
whereas the pure trace exponent equals the number of non-zero
scalars defining the trace.

The paper is organized as follows. Section \ref{preliminaries}
recalls the basic notions on algebras with trace and their
codimensions. 
Section \ref{sec general} classifies the traces
on $UT_n$ up to isomorphism, proves the incomparability of the
$T^{\tr}$-ideals associated with distinct traces, and establishes
further general results on trace identities.
Section \ref{sec weakly} is devoted to pure trace
identities and to weakly-degenerate traces. Section \ref{sec UT2}
gives the complete description for $UT_2$.

\begin{table}[ht]
\renewcommand{\arraystretch}{1.4}
\setlength{\tabcolsep}{10pt}
\begin{tabular}{lcccc}
\hline
Trace & $c_n^{\tr}$ & $c_n^{\ptr}$
      & $\exp^{\tr}$ & $\exp^{\ptr}$\\
\hline
$t_{0,0}$
& $2^{n-1}(n-2)+2$
& $0$ & $2$ & $0$\\
$t_{\alpha,0}$, $t_{0,\alpha}$
& $2^{n}+2^{n-1}(n-2)+1$
& $1$ & $2$ & $1$\\
$t_{\alpha,\alpha}$
& $2^{n}+2^{n-1}(n-2)+1$
& $2^{n-1}$ & $2$ & $2$\\
$t_{\alpha,\beta}$
& $2^{n-1}(n-2)+2^{n+1}-n$
& $2^{n}-n$ & $2$ & $2$\\
\hline
\end{tabular}
\smallskip
\caption{Codimensions and exponents of $UT_2$, for $n\geq 1$;
here $\alpha$ and $\beta$ are distinct non-zero scalars.}
\label{table UT2}
\end{table}

\section{\textbf{Algebras with trace}}\label{preliminaries}

Throughout this paper, $F$ will denote a field of characteristic zero. We shall consider only finite-dimensional unitary associative algebras over $F$.

\begin{defi}\label{trace def}
\emph{An algebra with trace} (or simply a \emph{trace algebra}) is an $F$-algebra $A$ endowed with a linear map $\operatorname{tr} \colon A \to A$, satisfying the following conditions, for all $a, b \in A$,

\begin{enumerate}
    \item $\operatorname{tr}(a)b = b\operatorname{tr}(a)$,
    \item $\operatorname{tr}(ab) = \operatorname{tr}(ba)$,
    \item $\operatorname{tr}(\operatorname{tr}(a)b) = \operatorname{tr}(a)\operatorname{tr}(b)$.
\end{enumerate}
\end{defi}

Notice that the first condition in the above definition implies that, for any $a \in A$, $\operatorname{tr}(a) \in Z(A)$, where $Z(A)$ denotes the center of the algebra $A$.
Given a trace algebra $A$, we shall use the symbol $(A,\operatorname{tr})$ if we need to specify the trace function defined on it.

In what follows, we shall consider only trace algebras whose trace takes values in $F \cdot 1\subseteq A$, where $1$ is the unit of the algebra $A$. By abuse of notation, we shall say that the trace takes values in $F$, by considering the identification $F \equiv F \cdot 1$.

\smallskip  

In this setting, one constructs $F\langle X, \operatorname{Tr} \rangle$, the \emph{free algebra with trace} on the countable set $X = \{x_1, x_2, \dots\}$ of free generators, where $\operatorname{Tr}$ is a formal trace. Let $\mathcal{M}$ denote the set of all monomials in the elements of $X$. Then $F\langle X, \operatorname{Tr} \rangle$ is the algebra generated by the free algebra $F\langle X \rangle$ together with the set of central (commuting) variables $\operatorname{Tr}(M)$ for $M \in \mathcal{M}$, subject to the conditions, for all $M, N \in \mathcal{M}$,
\begin{align*}
    \operatorname{Tr}(MN) &= \operatorname{Tr}(NM), \\
    \operatorname{Tr}(\operatorname{Tr}(M)N) &= \operatorname{Tr}(M)\operatorname{Tr}(N).
\end{align*}
That is to say,
\[
    F\langle X, \operatorname{Tr} \rangle \cong F\langle X \rangle \otimes F[\operatorname{Tr}(M) \mid M \in \mathcal{M}].
\]
The elements of the free algebra with trace are called \emph{trace polynomials}.

\smallskip
In this paper, we shall investigate the trace polynomial identities of specific trace algebras. 

\begin{defi} Let $(A, \operatorname{tr})$ be a trace algebra. We say that a trace polynomial $f(x_1, \dots, x_n, \operatorname{Tr}) \in F\langle X, \operatorname{Tr} \rangle$ is a \emph{trace identity} of $A$ if, after substituting the variables $x_i$ with arbitrary elements $a_i \in A$ and the formal trace $\operatorname{Tr}$ with the trace $\operatorname{tr}$, we obtain $0$.
\end{defi}
We denote by $\Id^{\tr}(A)$ the set of trace identities of $A$, which forms a trace $T$-ideal (or $T^{\operatorname{tr}}$-ideal) of the free algebra with trace. In other words, it is an ideal which is closed under the formal trace $\Tr$ and invariant under all endomorphisms of $F\langle X,\Tr\rangle$. Given a set of trace polynomials $S$, we shall indicate by $\gptr{S}$ the trace $T$-ideal generated by the elements of $S$.

As in the ordinary case, it can be proved that $\operatorname{Id}^{\operatorname{tr}}(A)$ is completely determined by the multilinear polynomials it contains. The vector space of multilinear elements of the free algebra with trace in the first $n$ variables is called the \emph{space of multilinear trace polynomials} in $x_1, \dots, x_n$. It is denoted by $MT_n$ ($MT$ stands for \textit{mixed trace}) and its elements are linear combinations of expressions of the type
\[
    \operatorname{Tr}(x_{i_1} \cdots x_{i_a}) \cdots \operatorname{Tr}(x_{j_1} \cdots x_{j_b}) x_{l_1} \cdots x_{l_c},
\]
where $\{i_1, \dots, i_a, \dots, j_1, \dots, j_b, l_1, \dots, l_c\} = \{1, \dots, n\}$.

The non-negative integer
\[
    c_n^{\operatorname{tr}}(A) = \dim_F \frac{MT_n}{MT_n \cap \operatorname{Id}^{\operatorname{tr}}(A)}
\]
is called the \emph{$n$-th trace codimension of $A$}.

Note that the $n$-th trace codimension of $A$ is bounded above by $(n+1)!$, which is the dimension of the vector space $MT_n$.

A prominent role among the elements of $MT_n$ is played by the so-called \emph{pure trace polynomials}, i.e., trace polynomials such that all the variables $x_1, \dots, x_n$ appear inside traces.

The vector space of multilinear pure trace polynomials in $x_1, \dots, x_n$ is
\[
    PT_n = \operatorname{span}_F \{ \operatorname{Tr}(x_{i_1} \cdots x_{i_a}) \cdots \operatorname{Tr}(x_{j_1} \cdots x_{j_b}) \mid \{i_1, \dots, j_b\} = \{1, \dots, n\} \}.
\]
We shall indicate the set of all \emph{pure trace polynomial identities} of a trace algebra $A$ by $\idptr{A}$.

Notice that, in general, $\Id^{\ptr}(A)$ is not a $T^{\tr}$-ideal of 
$F\langle X,\Tr\rangle$, since the product of a pure trace polynomial 
by an arbitrary trace polynomial need not be a pure trace polynomial. 
However, it is an ideal of the subalgebra of pure trace polynomials, 
invariant under all trace endomorphisms. Given a set $S$ of pure trace 
polynomials, we shall denote by $\langle S\rangle_{T^{\ptr}}$ the set 
of pure trace polynomials belonging to $\langle S\rangle_{T^{\tr}}$. If $\Id^{\ptr}(A)=\langle S\rangle_{T^{\ptr}}$, we say that 
$\Id^{\ptr}(A)$ is generated by $S$.

The non-negative integer
\[
    c_n^{\operatorname{ptr}}(A) = \dim_F \frac{PT_n}{PT_n \cap \operatorname{Id}^{\operatorname{tr}}(A)}
\]
is called the \emph{$n$-th pure trace codimension} of $A$.

It is not difficult to prove that $\dim_F PT_n = n!$. 

Even if the proof of this fact is quite classical, we report it since we shall use this type of argument later on in the paper. 
For a permutation $\sigma \in S_n$, write
\[
\sigma^{-1} = (i_1 \cdots i_{r_1}) (j_1 \cdots j_{r_2}) \cdots (l_1 \cdots l_{r_t})
\]
as a product of disjoint cycles, including one-cycles, and let us assume that $r_1 \geq r_2 \geq \cdots \geq r_t$. In this case, $\sigma$ is said to be of cyclic type $\lambda = (r_1, \dots, r_t)$. Then define the pure trace monomial $\text{ptr}_{\sigma} \in PT_n$ as
\[
\text{ptr}_{\sigma}(x_1, \dots, x_n) = \text{Tr} \left( x_{i_1} \cdots x_{i_{r_1}} \right) \text{Tr} \left( x_{j_1} \cdots x_{j_{r_2}} \right) \cdots \text{Tr} \left( x_{l_1} \cdots x_{l_{r_t}} \right).
\]
If $\displaystyle a = \sum_{\sigma \in S_n} \alpha_{\sigma} \sigma \in F S_n,$ define also
\[
\text{ptr}_a(x_1, \dots, x_n) = \sum_{\sigma \in S_n} \alpha_{\sigma} \text{ptr}_{\sigma}(x_1, \dots, x_n).
\]

Then, introduce the so-called trace monomial $mtr_{\sigma} \in MT_{n-1}$. It is defined so that
\begin{equation} \label{ptr mtr}
\text{ptr}_{\sigma}(x_1, \dots, x_n) = \text{Tr} \left( mtr_{\sigma}(x_1, \dots, x_{n-1}) x_n \right).
\end{equation}

Now, let $\varphi \colon F S_n \to PT_n$ be the map defined by 
\[
\varphi(a) = \text{ptr}_a(x_1, \dots, x_n).
\]
Clearly $\varphi$ is a linear isomorphism and so $\dim_F PT_n = \dim_F F S_n = n!$.

\smallskip

We end this section by describing the version of the Wedderburn-Malcev theorem for finite-dimensional algebras with trace (\cite[Theorem 26]{IoppoloKoshlukovLaMattina2021}). To this aim, given a trace algebra $A$, recall that a subset
(subalgebra, ideal) $S \subseteq A$ is a \emph{trace-subset} (\emph{subalgebra, ideal}) of $A$ if it is stable under the trace. Furthermore, $A$ is called a \emph{trace-simple algebra} if $A^2\not =0$ and $A$ has no non-trivial trace-ideals.

\begin{teo}
    Let $A$ be a finite-dimensional unitary algebra with trace $\tr$ over an algebraically closed field $F$
of characteristic $0$. Then there exists a semisimple trace-subalgebra $B$ such that
\[A= B + J(A) = B_1 \oplus\cdots \oplus B_q + J(A),\]
where $J= J(A)$ is the Jacobson radical of $A$ and $B_1,\dots, B_q$ are simple algebras.
\end{teo}

We shall now use this decomposition to recall how to compute important invariants of the algebras.
Recall that, in the ordinary case, Giambruno and Zaicev 
(\cite{GiambrunoZaicev1998,GiambrunoZaicev1999}) proved 
that the limit
\[
\exp(A)=\lim_{n\to\infty}\sqrt[n]{c_n(A)}
\]
exists and is an integer, called the \emph{exponent} of $A$.
In the context of trace algebras, if the trace is zero on the Jacobson radical $J(A)$ of $A$, it can also be shown (see \cite{GiambrunoIoppoloLaMattina2022}) that the \emph{trace exponent} of \( A \)
\[
\exp^{\text{tr}}(A) = \lim_{n \to \infty} \sqrt[n]{c_n^{\text{tr}}(A)}
\]
and the \emph{pure trace exponent} of \( A \)
\[
\exp^{\text{ptr}}(A) = \lim_{n \to \infty} \sqrt[n]{c_n^{\text{ptr}}(A)}
\]
exist and are integers.

Assuming, moreover, that $F$ is algebraically closed, 
there exists an algebraic way to compute these invariants.
 Let \( C_1, \dots, C_k \) be distinct subalgebras of \( A \) from the set \( \{B_1, \dots, B_q\} \) in the Wedderburn-Malcev decomposition. The algebra \( C = C_1 \oplus \dots \oplus C_k \) is called

\begin{itemize}
    \item[-]  \emph{admissible} if 
    \[
    C_1 J \cdots J C_{k-1} J C_k \neq 0,
    \]
    
    \item[-]  \emph{pure trace admissible} if 
    \[
    \text{tr}(C_1) \cdots \text{tr}(C_k) \neq 0,
    \]
    
    \item[-]  \emph{trace admissible} if 
    \[
    \text{tr}(C_1) \cdots \text{tr}(C_l) C_{l+1} J \cdots J C_{l+m-1} J C_{l+m} \neq 0,
    \]
    for some \( l, m \geq 0 \), \( l + m = k \).
\end{itemize}

Here, empty products are understood to be equal to $1$, and 
if there is no non-zero pure trace admissible subalgebra, the 
corresponding maximum is understood to be zero.

In \cite{GiambrunoIoppoloLaMattina2022}, it is shown that $\exp^{\text{tr}}(A)$ is the maximum dimension of a trace admissible subalgebra of $B$, while $\exp^{\text{ptr}}(A)$ is the maximum dimension of a pure trace admissible subalgebra of $B$.
Similarly, recall the ordinary exponent of $A$ is the maximum dimension of an admissible subalgebra of $B$.

\section{\textbf{General results on upper triangular matrices}}\label{sec general}

In this section, we begin the study of the algebra $UT_n$ of $n \times n$ upper triangular matrices over the field $F$. We shall see what kind of traces can be defined on it, and we shall investigate some general properties of its trace identities.

Let us start by understanding which traces can be defined on such an algebra. 
First, a simple remark is in order.

\begin{rem}\label{trace jacobson}
    If $\tr$ is a trace on the algebra $UT_n$, then $\tr$ vanishes on the Jacobson radical of $UT_n$.
\end{rem}

\begin{proof}
    Recall that $J(UT_n)=\text{span}_F\{e_{ij} \ | \ 1\leq  i< j\leq n\}$.
    Let $1\leq i<j\leq n$. Then, due to the linearity of the trace and according to property $(2)$ of Definition \ref{trace def}, one has that
    \[
    \tr(e_{ij})=\tr(e_{ii}e_{ij})=\tr(e_{ij}e_{ii})= \tr(0)=0.
    \]\end{proof}

\begin{defi}
A trace function $\tr$ on an algebra $A$ is said to be \emph{degenerate} if there exists a non-zero element $a\in A$ such that, for every $b \in A$,
\[
\tr(ab) = 0.
\]
\end{defi}

This is equivalent to saying that the bilinear form $f(x,y)=\tr(xy)$ is degenerate on $A$. 

\smallskip

As an immediate consequence of Remark \ref{trace jacobson} we get the following. 

\begin{coro}\label{degenerate UTn} 
Every trace function on $UT_n$, $n \ge 2$, is degenerate. 
\end{coro}

Actually, this is true in general for any algebra with a trace identically zero on the (non-zero) Jacobson radical, as stated below.

\begin{prop}
Let $ A = B+ J $, $J \neq 0$, be an algebra with trace $\tr$ such that $\tr(J) = 0$. Then $\tr$ is degenerate.
\end{prop}
\begin{proof}
Pick a non-zero element $a\in J$. Then, $ab\in J$ for any $b\in A$, because $J$ is an ideal. In particular, for any $b\in A$,  $\tr(ab)=0$, due to the fact that $\tr$ is zero on $J$ by hypotheses.
\end{proof}

With Remark \ref{trace jacobson} in mind, it is not difficult to deduce which are all the possible traces that can be defined on upper triangular matrices.

\begin{prop}\label{all traces}
Let $\tr$ be a trace on $UT_n$. Then there exists an $n$-tuple of scalars $(\alpha_1, \dots, \alpha_n)\in F^{n}$ such that
\[
\tr \left(\sum_{i\leq j} a_{ij} e_{ij} \right)= \sum_{i=1}^n  \alpha_{i} a_{ii}.
\]
\end{prop}
\begin{proof}
By linearity and according to Remark \ref{trace jacobson}, for any $a\in UT_n$,
    \[
    \tr(a)=\tr\left(\sum_{i\leq j} a_{ij} e_{ij} \right)=\sum_{i=1}^n \tr(a_{ii} e_{ii}).
    \]
Now, it is sufficient to note that the last term will be equal to $\sum_{i=1}^n a_{ii} \alpha_{i}$, for some $\alpha_i\in F$, because the restriction of $\tr$ is a linear map on the commutative algebra isomorphic to $F^n$.

Clearly, also the converse is true.  For each choice of the scalars $\alpha_i$'s, one gets a trace on $UT_n$.
\end{proof}

We shall use the symbol $t_{\alpha_1, \ldots, \alpha_n}$ to denote the above described traces. Notice that they are the same kind of traces that can be defined on diagonal matrices (see \cite[Remark 5]{IoppoloKoshlukovLaMattina2021}).

As we shall see shortly, proportional traces lead to closely
related trace identities (Lemma \ref{lemma phi alpha}),
whereas distinct ordered $n$-tuples give rise
to incomparable $T^{\tr}$-ideals
(Theorem \ref{trace parameters}).

\smallskip

Now, recall that, for any non-zero \( \alpha \in F \), given a trace polynomial \( f(x_1, \dots, x_k, \text{Tr}) \in MT_k \), one can
construct a new trace polynomial 
\[ 
f^\alpha(x_1, \dots, x_k, \text{Tr}) \] 
in the following way. For every monomial \( m_s(x_1, \dots, x_k) \) of \( f(x_1, \dots, x_k, \text{Tr}) \) containing \( s \) traces, 
\( f^\alpha(x_1, \dots, x_k, \text{Tr}) \) contains the monomial
\[
\alpha^{s} m_s(x_1, \dots, x_k).
\] Let \( \varphi_{\alpha} \colon F\langle X, \text{Tr} \rangle \to F\langle X, \text{Tr} \rangle \) be the linear map 
sending $f$ to $f^\alpha$.

Given any algebra \( (A,t) \) with trace \( t \), for any non-zero \( \alpha \in F \), we denote 
by \( t_{\alpha} \) the corresponding proportional trace to \( t \), i.e., \( t_{\alpha} = \alpha t \). 

The following result was proved in \cite[Lemma $1$]{GiambrunoIoppoloLaMattina2022}.

\begin{lemma}\label{lemma phi alpha}
Let \( f \in F\langle X, \Tr \rangle \). Then \( f \in \operatorname{Id}^{\tr}((A,t)) \) if, and only if, 
\[
\varphi_{\alpha^{-1}}(f) \in \operatorname{Id}^{\tr}((A,t_{\alpha})).
\]
\end{lemma}

This lemma allows us to describe the $T^{\tr}$-ideal of trace identities of $UT_n$ with trace $t_{\alpha, \dots, \alpha}$, for any $\alpha \in F \setminus \{0\}$, in terms of the corresponding $T^{\tr}$-ideal of the same algebra with standard trace, namely $t_{1, \dots, 1}$.

\begin{teo} \label{traces utn alpha}
Let $\alpha\in F\setminus\{0\}$. All trace identities of $(UT_n,t_{\alpha,\dots,\alpha})$ are consequences of
\begin{itemize}
\item[-]  $\Tr([x_1,x_2]x_3)$,
\item[-]  $\varphi_{{\alpha}^{-1}}(g)$, for all the identities $g$'s presented in \cite[Lemma 3.2]{Berele1996}.
\end{itemize}

\end{teo}
\begin{proof}
    It is enough to apply Lemma \ref{lemma phi alpha} to \cite[Theorem 3.4]{Berele1996} (see also \cite[Lemma 3.2]{Berele1996}).
\end{proof}

Let us return to the general context. In Proposition \ref{all traces}, we defined a trace by fixing an $n$-tuple of scalars. In particular, the set of scalars was ordered. A natural question that could arise is whether this order has a real effect. This question has an affirmative answer. 

 Let $(A,t)$ and $(B,t')$ be two algebras with trace. A homomorphism (isomorphism) of algebras $\phi \colon A \rightarrow B$
is said to be a \emph{homomorphism} (\emph{isomorphism})  \emph{of algebras with trace} if $\phi(t(a))=t'(\phi(a))$, for any $a\in A$.

\begin{prop}\label{permutation not iso}
Let $(\alpha_1,\dots,\alpha_n),(\beta_1,\dots,\beta_n)\in F^n$. Then $(UT_n,t_{\alpha_1,\dots,\alpha_n})$ and $(UT_n,t_{\beta_1,\dots,\beta_n})$ are isomorphic as algebras with trace if, and only if, $\alpha_i=\beta_i$ for every $i$.
\end{prop}
\begin{proof}
Let $\phi$ be an isomorphism of algebras with trace from $(UT_n,t_{\alpha_1,\dots,\alpha_n})$ to $(UT_n,t_{\beta_1,\dots,\beta_n})$. Then $\phi$ is an automorphism of the $F$-algebra $UT_n$, hence it is inner (\cite{BarkerKezlan}): $\phi(a)=uau^{-1}$, for some invertible $u\in UT_n$. Since $u$, $a$ and $u^{-1}$ are upper triangular, the diagonal entries of $uau^{-1}$ coincide with those of $a$, and so $t_{\beta_1,\dots,\beta_n}(\phi(a))=t_{\beta_1,\dots,\beta_n}(a)$. On the other hand, $\phi(t_{\alpha_1,\dots,\alpha_n}(a))=t_{\alpha_1,\dots,\alpha_n}(a)$, because $\phi$ is unital and the trace takes values in $F$. Hence $t_{\alpha_1,\dots,\alpha_n}(a)=t_{\beta_1,\dots,\beta_n}(a)$ for every $a\in UT_n$, and choosing $a=e_{ii}$ we get $\alpha_i=\beta_i$. The converse is trivial.
\end{proof}

As we shall prove below, distinct $n$-tuples
of scalars give not only non-isomorphic algebras with trace,
but also incomparable $T^{\tr}$-ideals
(Theorem \ref{trace parameters}).

\smallskip

In sharp contrast, the order of the scalars plays no role for the algebra $D_n$ of $n \times n$ diagonal matrices over $F$. In fact, in \cite[Remark 6]{IoppoloKoshlukovLaMattina2021}, the authors showed that, for any $\sigma$ in the symmetric group  $S_n$,  
\begin{equation}\label{Dn permutation}
\left( D_n, t_{\alpha_1, \dots, \alpha_n} \right)\cong \left(D_n, t_{\alpha_{\sigma(1)}, \dots, \alpha_{\sigma(n)}} \right).
\end{equation}

As we shall see in a moment, we can say something about the relation between the identities of $(UT_n, t_{\alpha_1, \dots, \alpha_n})$ and those of $(UT_n, t_{\alpha_{\sigma(1)}, \dots, \alpha_{\sigma(n)}})$ for a special $\sigma$. To this end, let us give the following definition. 

Consider two algebras with trace $(A,t_1)$ and $ (B, t_2)$. A \emph{trace antihomomorphism} is a linear map $\phi \colon A \rightarrow B$, such that, for any $a,b \in A$, 
\begin{itemize}
\item[-]   $\phi(ab)= \phi(b) \phi(a)$,
\item[-]  $\phi (t_1(a))=t_2(\phi(a))$.
\end{itemize}

In particular, if $\phi$ is bijective, it is called \emph{antiisomorphism}, and $(A,t_1)$ and $(B, t_2)$ are said to be \emph{antiisomorphic}.

\begin{prop}\label{antiismo sigma utn}
    $(UT_n, t_{\alpha_1, \dots, \alpha_n})$ is antiisomorphic to $(UT_n, t_{\alpha_{n}, \dots, \alpha_{1}})$.
\end{prop}
\begin{proof}
Define the map 
    \begin{align*}
        \psi \colon (UT_n, t_{\alpha_1, \dots, \alpha_n})&\rightarrow (UT_n, t_{\alpha_{n}, \dots, \alpha_{1}}) \\
        e_{ij} &\mapsto e_{n+1-j,n+1-i}.
    \end{align*}
    This is clearly an antihomomorphism: in fact
\begin{equation*}
\begin{split}
\psi(e_{jl})\psi(e_{ij}) 
&= e_{n+1-l,n+1-j} e_{n+1-j,n+1-i} \\
&= e_{n+1-l,n+1-i} \\
&= \psi(e_{il}) \\
&= \psi(e_{ij}e_{jl}).
\end{split}
\end{equation*}
Finally, we have also that 
\[
    \psi (t_{\alpha_1, \dots, \alpha_n}(e_{ii}))=\psi(\alpha_i)= t_{\alpha_{n}, \dots, \alpha_{1}}(e_{n+1-i,n+1-i})= t_{\alpha_{n}, \dots, \alpha_{1}}(\psi(e_{ii})).\]\end{proof}

In general, this does not say much about the trace identities of $UT_n$ with the two different traces, but we can at least try to infer something. We enunciate it in the general setting of antiisomorphic trace algebras. 

First recall that a multilinear polynomial $f(x_1,\dots, x_k,\operatorname{Tr})  \in F\langle X, \operatorname{Tr}\rangle $ is said to be \emph{symmetric} if, for any $ \sigma \in S_k$, one has that
\[
f(x_{\sigma(1)},\dots, x_{\sigma(k)},\operatorname{Tr}) = f(x_1,\dots, x_k,\operatorname{Tr})
\]

We shall use the symbol $\mbox{Sym}$ to denote the set of this kind of polynomials.

\begin{teo}\label{thm sym}
Let $(A,t_1)$ and $ (B, t_2)$ be antiisomorphic trace algebras. If $f \in \mbox{Sym}$, then $f \in \Id^{\tr}(A)$ if, and only if, $f \in \Id^{\tr}(B)$.
\end{teo}
\begin{proof}
Let $f=f(x_1,\dots,x_k,\Tr)$ be a symmetric multilinear
polynomial and let $\phi$ be the antiisomorphism between
$A$ and $B$.

Since each variable occurs exactly once in a multilinear
monomial, reversing the order of the variables in each word,
both inside and outside the traces, amounts to applying a
suitable permutation of the variables. Thus, this “reversal”
maps each $S_k$-orbit of multilinear monomials onto itself.
Since $f$ is symmetric, the monomials belonging to the same
orbit have the same coefficient in $f$. Hence $f$ is invariant
under such a reversal.

Therefore, for every evaluation of $f$ on $A$, say $\psi$,
$\phi(\psi(f))$ gives rise to an evaluation on $B$ of the
same polynomial $f$. In particular, being $\phi$ bijective,
$\psi(f)=0$ if, and only if, $\phi(\psi(f))=0$.
Again by bijectivity, these cover all possible evaluations.
\end{proof}

It is worth pointing out that the above result does not extend to polynomials
which are invariant under all permutations of their variables but are not
multilinear. Indeed, let $\alpha\neq 0$ and consider the trace polynomial
\[
f(x_1,x_2,\Tr)=\bigl(\Tr(x_1)-\Tr(x_2)-\alpha(x_1-x_2)\bigr)[x_1,x_2],
\]
which satisfies $f(x_2,x_1,\Tr)=f(x_1,x_2,\Tr)$. It is easy to see that $f$
is a trace identity of $(UT_2,t_{\alpha,0})$. However,
$f(e_{11},e_{12},t_{0,\alpha})=-\alpha e_{12}\neq 0$, so $f$ is not a trace
identity of the antiisomorphic algebra $(UT_2,t_{0,\alpha})$.

\smallskip

By applying Proposition \ref{antiismo sigma utn}, we get the following result.
\begin{coro}
    \[\idtr{(UT_n, t_{\alpha_1, \dots, \alpha_n})} \cap \mbox{Sym}= \idtr{(UT_n, t_{\alpha_{n}, \dots \alpha_{1}})} \cap \mbox{Sym}.\]
\end{coro}

By Proposition \ref{permutation not iso}, different $n$-tuples
of scalars give non-isomorphic algebras with trace. Although
pure trace identities do not detect the order of the scalars
(see Corollary \ref{pure trace Dn UTn} and (\ref{Dn permutation})),
the trace identities determine the ordered $n$-tuple of
trace parameters, as the following result shows.

\begin{teo}\label{trace parameters}
Let $(\alpha_1,\dots,\alpha_n),(\beta_1,\dots,\beta_n)\in F^n$.
Then
\[
\Id^{\tr}(UT_n,t_{\alpha_1,\dots,\alpha_n})
\subseteq
\Id^{\tr}(UT_n,t_{\beta_1,\dots,\beta_n})
\]
if, and only if, $\alpha_i=\beta_i$ for every $i$.
\end{teo}

\begin{proof}
If $\alpha_i=\beta_i$ for every $i$, the inclusion is clear.

For $n=1$, the polynomial $\Tr(x_1)-\alpha_1x_1$ is a trace
identity of $(UT_1,t_{\alpha_1})$, whereas its evaluation at
$x_1=1$ on $(UT_1,t_{\beta_1})$ is $\beta_1-\alpha_1$.
Thus the assertion holds.

Let $n\geq 2$ and consider the multilinear trace polynomial
\[
\begin{aligned}
f={}&\Tr(x_1)\prod_{j=1}^{n-1}[x_{2j},x_{2j+1}]\\
&-\sum_{i=1}^{n}\alpha_i
\left(\prod_{j=1}^{i-1}[x_{2j},x_{2j+1}]\right)
x_1
\left(\prod_{j=i}^{n-1}[x_{2j},x_{2j+1}]\right),
\end{aligned}
\]
where the products are taken in increasing order of $j$
and empty products are equal to $1$.

Consider an arbitrary evaluation $\bar x_1,\dots,\bar x_{2n-1}$
in $UT_n$. Since every commutator is strictly upper triangular,
for every $i=1,\dots,n$ we have
\[
\begin{aligned}
&\left(\prod_{j=1}^{i-1}[\bar x_{2j},\bar x_{2j+1}]\right)
\bar x_1
\left(\prod_{j=i}^{n-1}[\bar x_{2j},\bar x_{2j+1}]\right)\\
&\qquad=(\bar x_1)_{ii}
\prod_{j=1}^{n-1}[\bar x_{2j},\bar x_{2j+1}].
\end{aligned}
\]
Indeed, the $n-1$ strictly upper triangular factors force
the indices in any non-zero product of matrix units to pass
successively through the indices $1,\dots,n$. Thus the factor $\bar x_1$
can contribute only its $i$-th diagonal entry.

Since
\[
t_{\alpha_1,\dots,\alpha_n}(\bar x_1)
=\sum_{i=1}^{n}\alpha_i(\bar x_1)_{ii},
\]
it follows that
\[
f\in\Id^{\tr}(UT_n,t_{\alpha_1,\dots,\alpha_n}).
\]

Now, assume that $\alpha_r\neq\beta_r$ for some $r$.
Consider the evaluation
\[
\bar x_1=e_{rr},\qquad
\bar x_{2j}=e_{jj},\qquad
\bar x_{2j+1}=e_{j,j+1},
\quad j=1,\dots,n-1,
\]
on $(UT_n,t_{\beta_1,\dots,\beta_n})$. Since
$[e_{jj},e_{j,j+1}]=e_{j,j+1}$, this evaluation gives
\[
\bar f=(\beta_r-\alpha_r)e_{1n}\neq 0.
\]
Hence $f$ is not a trace identity of
$(UT_n,t_{\beta_1,\dots,\beta_n})$, so the stated inclusion
cannot hold. This completes the proof.
\end{proof}

In particular, the $T^{\tr}$-ideals associated with distinct
traces on $UT_n$ are pairwise incomparable with respect to
inclusion.

\smallskip

We conclude this section by stating the last general result about trace identities of upper triangular matrices.

\begin{teo}\label{degree n}
   Let $(UT_n,t_{\alpha_1, \dots, \alpha_n})$ be the algebra of $n\times n$ upper triangular matrices endowed with trace $t_{\alpha_1, \dots, \alpha_n}$, where every $\alpha_i \neq 0$. 
   If there exist $i,j$ such that $\alpha_i\not =\alpha_j$, then $UT_n$ does not satisfy any multilinear trace identity of degree $n$ which is not a consequence of $[x_1, x_2]$.
\end{teo}
\begin{proof}
Suppose that there exists a multilinear trace identity of
degree $n$, say $f$, which is not a consequence of $[x_1,x_2]$.
In particular,
$f\in\Id^{\tr}(D_n,t_{\alpha_1,\dots,\alpha_n})$, since
\[
\Id^{\tr}(UT_n,t_{\alpha_1,\dots,\alpha_n})
\subseteq
\Id^{\tr}(D_n,t_{\alpha_1,\dots,\alpha_n}).
\]
This contradicts \cite[Theorem 2]{IoppoloKoshlukovLaMattina2021book},
which holds under the additional assumption that all the
$\alpha_i$'s are non-zero (see the counterexample below). 
\end{proof}

The above theorem is no longer true if some of the scalars 
$\alpha_i$ are allowed to be zero. Indeed, consider the algebra 
$(UT_4,t_{1,-1,0,0})$ and the multilinear pure trace polynomial
\[
f=\Tr\bigl((\Tr(x_1)x_2-\Tr(x_2)x_1)
           (\Tr(x_3)x_4-\Tr(x_4)x_3)\bigr).
\]
Since both factors inside the outer trace have trace zero, 
their first two diagonal entries coincide. Hence, the same 
holds for their product, and so $f$ is a trace identity of 
$(UT_4,t_{1,-1,0,0})$. However, $f$ is not a consequence of 
$[x_1,x_2]$, since on the commutative algebra $(D_2,t_{1,1})$ 
one gets $f(e_{11},e_{22},e_{11},e_{22})=2\neq 0$.

\smallskip

This example also shows that the assumption that all the
trace parameters are non-zero cannot be dropped in general
in \cite[Theorem 2]{IoppoloKoshlukovLaMattina2021book}.

\section{\bf{On weakly-degenerate traces of $UT_n$}}\label{sec weakly}

As we shall see in this section, pure traces have a particular role in the context of upper triangular matrix algebras. In particular, we intend to prove several results in this direction.

Let us begin by giving a general result for algebras with zero trace on the Jacobson radical. For this kind of algebras, the presence of the Jacobson radical has no effect on the \emph{pure trace identities} in a well-defined sense. 

\begin{prop}\label{ptr radical}
    Let $(A,\tr)$ be a trace algebra with Wedderburn-Malcev decomposition $A=B+J$. If the trace $\tr$ is identically zero on $J$, then \[
    \Id^{\ptr}(A)= \Id^{\ptr}(B).
    \]
\end{prop}
\begin{proof}
Obviously $\Id^{\ptr}(A)\subseteq \Id^{\ptr}(B)$, because $B$ is a subalgebra of $A$.

Let us prove the converse. 
Take $f(x_1,\dots, x_n, \Tr)$ in $\Id^{\ptr}(B) \cap PT_n$. Fix an evaluation $f(a_1, \dots, a_n,\tr)$ in $A$. Here we are tacitly assuming that such an evaluation is made on the bases of $B$ and $J$. If at least one $a_i\in J$, then $f(a_1, \dots, a_n,\tr)=0$, because $J$ is a two-sided ideal, $\tr$ is identically zero on $J$ and $f$ is a pure trace polynomial. Otherwise, that is all the $a_i$'s belong to $B$, we get that $f(a_1, \dots, a_n,\tr)=0$ because $f$ is a trace identity of $B$.
\end{proof}

Due to Remark \ref{trace jacobson}, we can specialize this proposition to the case of the upper triangular matrix algebra, which has, as semisimple maximal subalgebra, the algebra of diagonal matrices. 
\begin{coro}\label{pure trace Dn UTn}
Let $D_n$ be the algebra of diagonal matrices with trace function $t_{\alpha_1, \dots, \alpha_n}$ and let $UT_n$ be the algebra of upper triangular matrices with the same trace. Then,
    \[ \Id^{\ptr}(D_n, t_{\alpha_1,\dots, \alpha_n})= \Id^{\ptr}(UT_n, t_{\alpha_1,\dots, \alpha_n}).\]
\end{coro}

This enables us, when dealing with the pure trace identities of $UT_n$, to focus on the pure trace polynomial identities of $D_n$, which seem easier to deal with and in which case there are already known results. 

\medskip

Now, we introduce a class of traces, which in some sense satisfy a weaker condition than that of a \emph{non-degenerate trace} (keep in mind Corollary \ref{degenerate UTn}).
Recall that a trace $\tr$ on $A$ is non-degenerate if $\tr(ab)=0$, for any $b$, implies that $a=0$.

\begin{defi}\label{weakly def}
Let $A = B + J$ be an algebra with trace $\tr$ such that $\tr(J) = 0$. We say that $\tr$ is \emph{weakly non-degenerate} if $\tr(ab)=0$, for any $b$, implies that $a \in J$. Otherwise, we say that $\tr$ is \emph{weakly-degenerate}.
\end{defi}

With this definition in mind, let us describe the weakly non-degenerate traces on $UT_n$. 

\begin{prop} \label{wd lemma}
    Let $(UT_n, t_{\alpha_1, \dots, \alpha_n})$ be the algebra of $n\times n$ upper triangular matrices with trace function $t_{\alpha_1, \dots, \alpha_n}$. Then, $t_{\alpha_1, \dots, \alpha_n}$ is weakly non-degenerate if, and only if,  all the scalars $\alpha_i$ are non-zero.
\end{prop}
\begin{proof}
Firstly, suppose that $t_{\alpha_1, \dots, \alpha_n}$ is weakly non-degenerate on $UT_n$. Assume that there exists $\alpha_i=0$. We claim that $t_{\alpha_1, \dots, \alpha_n}(e_{ii}a)=0$, for any $a\in UT_n$. This leads to a contradiction, because $e_{ii}\not \in J(UT_n)$. Let $ \displaystyle a=\sum_{l\leq j} a_{lj} e_{lj}\in UT_n$. Using the linearity of the trace and Remark \ref{trace jacobson}, we get
\begin{equation*}
    \begin{split}
      t_{\alpha_1, \dots, \alpha_n}(e_{ii}a) 
      &= t_{\alpha_1, \dots, \alpha_n} \left(\sum_{j = i}^n a_{ij} e_{ij} \right) \\ 
      &= t_{\alpha_1, \dots, \alpha_n} \left(a_{ii}e_{ii} \right)+ t_{\alpha_1, \dots, \alpha_n} \left(\sum_{j = i+1}^n a_{ij} e_{ij} \right) \\
      &= \alpha_i a_{ii}.   
    \end{split}
\end{equation*}

\smallskip

   Let us now prove the converse. Suppose that all the scalars $\alpha_i$'s are non-zero. We want to show that the corresponding trace is weakly non-degenerate. Let 
   $a=\sum_{l\leq j} a_{lj} e_{lj}\in UT_n$ such that $t_{\alpha_1, \dots, \alpha_n}(ab)=0$, for any $b\in UT_n$.
In particular, it vanishes for any $b=e_{ii}$, $1\leq i\leq n$. Hence

\begin{align*}
    0&=t_{\alpha_1, \dots, \alpha_n}(a e_{ii})= t_{\alpha_1, \dots, \alpha_n} \left(\sum_{l\leq j} a_{lj} e_{lj} e_{ii} \right)= t_{\alpha_1, \dots, \alpha_n}(a_{ii} e_{ii})=\alpha_i a_{ii}.
\end{align*}
Therefore $a_{ii}=0$, for every $1\leq i\leq n$, which means that \[a=\sum_{l< j} a_{lj} e_{lj}\in J(UT_n).\] That is to say, the trace is weakly non-degenerate. \end{proof}

It merits attention that the weakly-degenerate traces on $UT_n$ (namely, the $t_{\alpha_1, \dots, \alpha_n}$'s such that $\alpha_i=0$ for some $i)$ correspond to the degenerate traces on $D_n$ (see \cite[Lemma 7]{IoppoloKoshlukovLaMattina2021}).

\medskip

Let us now see what can be said about the pure trace identities of $D_n$ with non-degenerate traces (and, consequently, of $UT_n$ with weakly non-degenerate traces).

\begin{prop}\label{pure trace Dn} Let $D_n$ be the algebra of diagonal matrices with a non-degenerate trace function $t_{\alpha_1, \dots, \alpha_n}$ (namely, all the $\alpha_i$'s are different from zero). Then,
   \[\Id^{\ptr}(D_n, t_{\alpha_1,\dots, \alpha_n})=\gpptr{ \operatorname{Tr}(gx)\ | \ g\in \Id^{\tr}(D_n, t_{\alpha_1,\dots, \alpha_n})}.\]
\end{prop}
\begin{proof}
The inclusion ‘‘$\supseteq$’’ is trivial. Let us show the opposite one. 
    Let $f=f(x_1\dots, x_k,\operatorname{Tr}) \in \operatorname{PT}_k$ be a multilinear pure trace identity of $D_n$. Then, $f=\operatorname{Tr}(hx_k)$, for some $h\in \operatorname{MT}_{k-1}$ (see the arguments used to give the definition in (\ref{ptr mtr})).

Consider, for every $1\leq i\leq n$, an evaluation of $f$ in a basis of $D_n$, such that $x_{k}$ is evaluated in $e_{ii}$. In particular, specializing this evaluation to $h$, we have that 
$$
\bar h=\sum_{j=1}^n a_je_{jj},
$$ 
for some $a_{j}\in F$. In particular, the evaluations of $hx_k$ and $\Tr(hx_k)$ are equal to $a_ie_{ii}$ and $\alpha_ia_i 1$, respectively. Since $f=\Tr(hx_k)$ is a trace identity of $D_n$ and $\alpha_i$ is different from zero (by hypothesis), we can deduce that $a_i=0$. This is true for any $1\leq i\leq n$. This says that $\bar h=0$, which means that $h$ is a trace identity of $D_n$, as desired.
\end{proof}

Note that this proof does not work on $UT_n$, because every trace is zero on its Jacobson radical. Therefore, from the assertion of the proof ‘‘$f=\Tr(hx_k)$ is a trace identity’’ (for $UT_n$),  one could only deduce that $h$ is such that all its evaluations belong to the Jacobson radical of $UT_n$. 

Another observation that clarifies this phenomenon is given in the following example.

\begin{Example}
The polynomial $\Tr([x_1, x_2]x_3)$ is a trace identity of $UT_n$ endowed with any trace. For $n\ge 2$, however, $[x_1,x_2]$ does not vanish on such an algebra.
\end{Example}

As a consequence of Corollary \ref{pure trace Dn UTn} and Proposition \ref{pure trace Dn}, we can only state the following result.

\begin{prop} \label{prop 22}
Let $UT_n$ with a weakly non-degenerate trace $t_{\alpha_1, \dots, \alpha_n}.$
  Then,  \[\Id^{\ptr}(UT_n, t_{\alpha_1,\dots, \alpha_n})=\gpptr{\operatorname{Tr}(gx)\ | \ g\in \Id^{\tr}(D_n, t_{\alpha_1,\dots, \alpha_n})}.\]
\end{prop}

For the rest of this section, we shall study the class of upper triangular algebras with weakly-degenerate traces. More precisely, in light of Proposition \ref{wd lemma}, we shall focus our attention on
algebras of the type $(UT_n, t_{\alpha_1, \dots, \alpha_n})$ with $\alpha_i=0$, for some $i$. 

One should keep in mind that this is the most general situation. In fact, assuming only that $\alpha_n=0$ (in the spirit of the works done for $D_n$)  may not cover all possible cases (see Theorem \ref{trace parameters}), even if, in our context, it will suffice.

\medskip 

As a corollary of \cite[Theorem 7]{IoppoloKoshlukovLaMattina2022}, we get the following result.

\begin{teo}\label{th 7}
Assume that $\alpha_i=0$, for some $i\in\{1,\ldots,n+1\}$.
Then every trace identity of
$(UT_{n+1},t_{\alpha_1,\dots,\alpha_{n+1}})$
can be written as the sum of a consequence of pure trace
identities and a trace identity which is a consequence
of the commutator $[x_1,x_2]$.
\end{teo}
\begin{proof}
Let $f$ be a trace identity of
$(UT_{n+1},t_{\alpha_1,\dots,\alpha_{n+1}})$. In particular,
$f$ is a trace identity of $(D_{n+1},t_{\alpha_1,\dots,\alpha_{n+1}})$.
By (\ref{Dn permutation}) and the proof of
\cite[Theorem 7]{IoppoloKoshlukovLaMattina2022}, where the
variables outside the traces are reordered by using the
commutativity law, $f$ is congruent, modulo the consequences
of $[x_1,x_2]$, to a consequence $g$ of pure trace identities
of $(D_{n+1},t_{\alpha_1,\dots,\alpha_{n+1}})$.
Thus $f=g+h$, where $h$ is a consequence of $[x_1,x_2]$.
By Corollary \ref{pure trace Dn UTn}, $g$ is also a consequence
of pure trace identities of $(UT_{n+1},t_{\alpha_1,\dots,\alpha_{n+1}})$.
Hence $h=f-g$ is a trace identity of this algebra, and
the proof is complete.
\end{proof}

As we shall see in a concrete example in the last section of the paper, in the
above theorem the commutator $[x_1,x_2]$ cannot be replaced by the product of
$n+1$ commutators.

\smallskip

We conclude this section with the following result.

\begin{teo}\label{trace n+1}
Let $\alpha_1,\ldots,\alpha_n\in F\setminus\{0\}$ be non-zero
scalars. If
\[
\Id^{\tr}(D_n,t_{\alpha_1,\ldots,\alpha_n})
=
\langle f_1(x_1,\ldots,x_k),\ldots,f_s(x_1,\ldots,x_h),
[x_1,x_2]\rangle_{T^{\tr}}
\]
then $\Id^{\tr}(UT_{n+1},t_{\alpha_1,\dots,\alpha_n,0})$
is generated by
\begin{itemize}
    \item[-] $\Tr(f_1(x_1,\ldots,x_k)x_{k+1}),\ldots,
    \Tr(f_s(x_1,\ldots,x_h)x_{h+1})$,
    \item[-]  trace identities of
    $(UT_{n+1},t_{\alpha_1,\dots,\alpha_n,0})$ which are
    consequences of $[x_1,x_2]$.
\end{itemize}
\end{teo}
\begin{proof}
By \cite[Theorem 11]{IoppoloKoshlukovLaMattina2022},
the trace identities of $(D_{n+1},t_{\alpha_1,\dots,\alpha_n,0})$
are generated by
$\Tr(f_1(x_1,\ldots,x_k)x_{k+1}),\ldots,
\Tr(f_s(x_1,\ldots,x_h)x_{h+1})$ and $[x_1,x_2]$.

Since the former polynomials are pure trace identities,
by Corollary \ref{pure trace Dn UTn} they are also trace
identities of $(UT_{n+1},t_{\alpha_1,\dots,\alpha_n,0})$.

Now, let $f$ be a trace identity of
$(UT_{n+1},t_{\alpha_1,\dots,\alpha_n,0})$.
Since $f$ is also a trace identity of
$(D_{n+1},t_{\alpha_1,\dots,\alpha_n,0})$,
we can write $f=g+h$, where $g$ is a consequence of
$\Tr(f_1(x_1,\ldots,x_k)x_{k+1}),\ldots,
\Tr(f_s(x_1,\ldots,x_h)x_{h+1})$ and $h$ is a consequence
of $[x_1,x_2]$.

Hence, $h=f-g$ is a trace identity of
$(UT_{n+1},t_{\alpha_1,\dots,\alpha_n,0})$,
and the proof is complete.
\end{proof}

It is important to remark that the above result also holds for 
$$
(UT_{n+1}(F), t_{\alpha_1, \dots,0,\dots \alpha_n}),
$$ 
which means adding a zero not necessarily in the last position of the $(n+1)$-tuple of scalars. This is mainly due to (\ref{Dn permutation}).

\section{\textbf{On the trace identities of $UT_2$}}\label{sec UT2}

In this section, we deal with the algebra $UT_2$ of $2\times 2$ upper triangular matrices. We describe its mixed and pure trace identities for every scalar-valued trace. According to Proposition \ref{all traces}, we have to deal with the following cases:
\begin{itemize}
\item[-]  $t_{0,0}$,
\item[-] $t_{\alpha, \alpha}$, $\alpha\not =0$,
\item[-] $t_{\alpha,0}$ and $t_{0,\alpha},$  $\alpha\not =0$,
\item[-] $t_{\alpha,\beta}$, for distinct non-zero $\alpha, \beta \in F$.
\end{itemize}

The first case is the trivial one. In fact, it follows directly from \cite{Malcev}.

\begin{teo}
    $\Id^{\tr}((UT_2, t_{0,0}))=\gptr{[x_1,x_2][x_3,x_4], \Tr(x)}$. Moreover, 
    \[
    c_n^{\tr}(UT_2, t_{0,0})= 2^{n-1}(n-2)+2.
    \]
\end{teo}

The $T^{\tr}$-ideal of $UT_2$ with the second kind of traces is a particular case of Theorem \ref{traces utn alpha}. We report it below, making explicit the $\varphi_{\alpha^{-1}}(g)$'s presented in such a theorem. Notice that the identity in $4)$ presented in the next theorem is the Cayley-Hamilton polynomial of degree $2$ under the action of $\varphi_{\alpha^{-1}}$.

\begin{teo}\label{UT2 alpha alpha} 
Let $\alpha\in F$, $\alpha \neq 0$. Then, the $T^{\tr}$-ideal 
of trace identities of $(UT_2, t_{\alpha,\alpha})$ is generated 
by the following trace polynomials: 
    \begin{itemize}
        \item[1)] $[x_1,x_2][x_3,x_4]$,
        \item[2)] $\Tr([x_1,x_2]x_3)$,
        \item[3)] $\Tr(x_1)[x_2,x_3]-\alpha 
        (x_1[x_2,x_3] + [x_2,x_3]x_1)$,
        \item[4)] $\Tr(x_1)\Tr(x_2) + \alpha^2 (x_1 x_2 + x_2 x_1) 
        - \alpha (\Tr(x_1) x_2 + \Tr(x_2) x_1 + \Tr(x_1 x_2))$.
    \end{itemize}
    Furthermore, 
    \[
    c_n^{\tr}(UT_2, t_{\alpha,\alpha})
    =2^n+2^{n-1}(n-2)+1.
    \]
\end{teo}

\begin{proof}
As stated before, the generators of the $T^{\tr}$-ideal follow 
directly by Theorem \ref{traces utn alpha}, by writing the 
$\varphi_{\alpha^{-1}}(g)$'s for $n=2$. 

Let us now calculate the trace codimension.
To this end, our first goal consists in proving that the 
following monomials form a basis of $MT_n$, modulo 
$MT_n\cap \Id^{\tr}{(UT_2,t_{\alpha,\alpha})}$, 
for every $n\geq 1$:
\begin{equation} \label{generators set 0}
\begin{split}
&\Tr(x_{i_1}\cdots x_{i_s})x_{j_1}\cdots x_{j_{n-s}}, 
\quad i_1<\dots<i_s,\ j_1<\dots<j_{n-s},\\
&x_{l_1}\cdots x_{l_r}[x_k,x_{m_1},\dots,x_{m_{n-r-1}}], 
\quad l_1<\dots<l_r,\ k>m_1<\dots<m_{n-r-1}.
\end{split}
\end{equation}

Notice that $0\leq s\leq n$, where for $s=0$ 
the trace factor is omitted and we obtain the monomial 
$x_1\cdots x_n$. Moreover, $0\leq r\leq n-2$, since the 
commutator must contain at least two variables.

Firstly, let us prove that the above polynomials 
span $MT_n$ modulo 
$MT_n\cap \Id^{\tr}(UT_2,t_{\alpha,\alpha})$. 
Let $f\in MT_n$. Hence, $f$ is a linear combination of 
monomials of the type
\begin{equation}\label{standard monomial 0}
\Tr(x_{i_1}\cdots x_{i_a})\cdots
\Tr(x_{j_1}\cdots x_{j_b})x_{l_1}\cdots x_{l_c},
\end{equation}
where $\{i_1,\dots,i_a,j_1,\dots,j_b,l_1,\dots,l_c\}
=\{1,\dots,n\}$.

The trace identity in $4)$ allows us to reduce the number 
of traces in a monomial to at most one. Furthermore, according to 
$\Tr([x_1,x_2]x_3)$ we can order the variables inside a trace. 
So far we may assume that a monomial as in 
(\ref{standard monomial 0}) 
(modulo $\Id^{\tr}{(UT_2,t_{\alpha,\alpha})}\cap MT_n$) 
is of the type 
\[
\Tr(x_{i_1}\cdots x_{i_a})x_{l_1}\cdots x_{l_b},
\quad i_1<\dots<i_a,
\] 
for certain indices $l_1,\dots,l_b$ such that 
$\{i_1,\dots,i_a,l_1,\dots,l_b\}=\{1,\dots,n\}$.

By invoking the proof of \cite[Theorem 4.1.5]{GiambrunoZaicev}, 
the identity $[x_1,x_2][x_3,x_4]$ allows us to consider 
(in absence of trace) 
the ordered monomial $x_1\cdots x_n$ and 
monomials of the type:
\[
x_{l_1}\cdots x_{l_r}[x_k,x_{m_1},\dots,x_{m_{n-r-1}}],
\quad l_1<\dots<l_r,\ k>m_1<\dots<m_{n-r-1}.
\]

Finally, the trace identity 
$\Tr(x_1)[x_2,x_3]-\alpha(x_1[x_2,x_3]
+ [x_2,x_3]x_1)$ 
(together with the above conclusion) allows us to consider 
only ordered variables (no trace) in front of commutators.

We have now proved the first claim, i.e., the monomials in 
(\ref{generators set 0}) 
span $MT_n$ modulo 
$MT_n\cap\Id^{\tr}(UT_2,t_{\alpha,\alpha})$.

\smallskip

Let us now show their linear independence.
Suppose, if it is possible, that there exists a linear 
combination of monomials of the type in 
(\ref{generators set 0}), which is a trace identity of 
$(UT_2,t_{\alpha,\alpha})$, say 
\begin{equation*}
\begin{split}
g(x_1,\dots,x_n,\text{Tr})
&=\sum_{I,J}\mu_{I,J}\,
\text{Tr}(x_{i_1}\cdots x_{i_s})x_{j_1}\cdots x_{j_{n-s}}\\ 
&+\sum_{L,M,k}\mu_{L,M,k}\,
x_{l_1}\cdots x_{l_r}[x_k,x_{m_1},\dots,x_{m_{n-r-1}}],
\end{split}
\end{equation*}
where $I=\{x_{i_1},\dots,x_{i_s}\}$, 
$J=\{x_{j_1},\dots,x_{j_{n-s}}\}$, 
$i_1<\dots<i_s$, $j_1<\dots<j_{n-s}$,
$L=\{x_{l_1},\dots,x_{l_r}\}$, 
$M=\{x_{m_1},\dots,x_{m_{n-r-1}}\}$, 
and $l_1<\dots<l_r$, $k>m_1<\dots<m_{n-r-1}$.
We claim that $g$ is the zero polynomial 
(i.e., all the coefficients are zeros). 

Suppose that, for some fixed  
$I=\{x_{i_1},\dots,x_{i_s}\}$ and 
$J=\{x_{j_1},\dots,x_{j_{n-s}}\}$, 
with $0<s<n$, 
one has that $\mu_{I,J}\neq 0$. 
We consider the following evaluation $\psi$:  
\[
x_{i_1}=\cdots=x_{i_s}=e_{11},\quad
x_{j_1}=\cdots=x_{j_{n-s}}=e_{22},\quad
\text{Tr}=t_{\alpha,\alpha}.
\]

By using the orthogonality of $e_{11}$ and $e_{22}$, 
it follows that 
\[
\psi(g)=\mu_{I,J}\alpha e_{22}
+\mu_{J,I}\alpha e_{11}=0.
\]

Hence $\mu_{I,J}=0$, because $\alpha\neq 0$ and 
$e_{11},e_{22}$ are linearly independent. 
This is in contradiction with the above assumption and, 
in particular, we can deduce that all the $\mu_{I,J}$'s 
with $0<s<n$ are zero.

Now, by considering the evaluation 
$x_1=\cdots=x_n=e_{11}$, we get
\[
\mu_{\emptyset,\{x_1,\dots,x_n\}}e_{11}
+\alpha\mu_{\{x_1,\dots,x_n\},\emptyset}(e_{11}+e_{22})
=0.
\]
Hence, also the coefficients corresponding 
to $s=0$ and $s=n$ are zero.

At this point, the proof of 
\cite[Theorem 4.1.5]{GiambrunoZaicev} shows that also all 
the coefficients $\mu_{L,M,k}$'s are zero. 
Just to recall briefly the method: one just has to consider 
the evaluation
\[
x_{l_1}=\cdots=x_{l_r}=e_{11}+e_{22},\quad
x_{m_1}=\cdots=x_{m_{n-r-1}}=e_{22},\quad x_k=e_{12}.
\]

Let us now calculate the codimensions. 
We only have to count how many elements in 
(\ref{generators set 0}) there are. 
Let us concentrate on the polynomials of the first type. 
For a fixed $s$, there are exactly $\binom{n}{s}$ monomials of the type  
\[
\Tr(x_{i_1}\cdots x_{i_s})x_{j_1}\cdots x_{j_{n-s}},
\quad i_1<\dots<i_s,\ j_1<\dots<j_{n-s}.
\] 

Hence, these polynomials are exactly  
\[
\sum_{s=0}^{n}\binom{n}{s}=2^n.
\]  

The monomials of the second type are 
$2^{n-1}(n-2)+1$ 
(see again \cite[Theorem 4.1.5]{GiambrunoZaicev}), 
since the ordered monomial $x_1\cdots x_n$ 
has already been counted among the monomials of the first type.
In conclusion, we get that  
\[
c_n^{\tr}(UT_2,t_{\alpha,\alpha})
=2^n+2^{n-1}(n-2)+1.
\] 
\end{proof}

Let us now concentrate on the more interesting cases: ($UT_2, t_{\alpha,\beta}$), where $\alpha,\beta$ are distinct scalars, of which at most one is zero. We shall provide a set of generators for the trace identities and compute the codimensions.

\smallskip

Let us begin with the presence of exactly one zero-scalar.

\begin{teo}\label{trace alpha 0} 
Let $\alpha\in F$, $\alpha\neq 0$. Then, the $T^{\tr}$-ideal 
of trace identities of $(UT_2,t_{\alpha,0})$ is generated 
by the following trace polynomials: 
    \begin{itemize}
        \item[1)] $[x_1,x_2][x_3,x_4]$,
        \item[2)] $\Tr(x_1)\Tr(x_2)-\alpha\Tr(x_1x_2)$,
        \item[3)] $(\Tr(x_1)-\alpha x_1)[x_2,x_3]$.
    \end{itemize}
    Furthermore, 
    \[
    c_n^{\tr}(UT_2,t_{\alpha,0})
    =2^n+2^{n-1}(n-2)+1.
    \]
\end{teo}

\begin{proof}
Let us consider the $T^{\tr}$-ideal generated by the above 
polynomials: 
\[
I:=\gptr{[x_1,x_2][x_3,x_4],
\Tr(x_1)\Tr(x_2)-\alpha\Tr(x_1x_2),
(\Tr(x_1)-\alpha x_1)[x_2,x_3]}.
\] 
A straightforward computation yields 
$I\subseteq\Id^{\tr}(UT_2,t_{\alpha,0})$.

Let us now prove the opposite inclusion. 
A similar argument to the one used in the proof of 
Theorem \ref{UT2 alpha alpha} allows us to show that 
the monomials 
\begin{equation}\label{generators set 1}
\begin{split}
&\Tr(x_{i_1}\cdots x_{i_s})x_{j_1}\cdots x_{j_{n-s}}, 
\quad i_1<\dots<i_s,\ j_1<\dots<j_{n-s},\\
&x_{l_1}\cdots x_{l_r}[x_k,x_{m_1},\dots,x_{m_{n-r-1}}], 
\quad l_1<\dots<l_r,\ k>m_1<\dots<m_{n-r-1}
\end{split}
\end{equation}
span $MT_n$, modulo $MT_n\cap I$, for every $n\geq 1$.

As in the previous theorem, we assume 
$0\leq s\leq n$ and $0\leq r\leq n-2$, where for $s=0$ 
the trace factor is omitted.

In fact, even if the trace polynomials generating $I$ differ 
from the generators of the $T^{\tr}$-ideal of 
$(UT_2,t_{\alpha,\alpha})$, the former still provide 
information about $MT_n$ (mod $I$) analogous to those 
provided by the latter about $MT_n$ 
(mod $\idtr{UT_2,t_{\alpha,\alpha}}$). 
Here it is important to note that $\Tr([x_1,x_2]x_3)$ 
is a consequence of the trace identity 
$\Tr(x_1)\Tr(x_2)-\alpha\Tr(x_1x_2)$.

It remains to prove that the monomials in 
(\ref{generators set 1}) are linearly independent modulo 
$\Id^{\tr}(UT_2,t_{\alpha,0})$.
Therefore, suppose that there exists a linear combination 
of monomials of the type in (\ref{generators set 1}), 
which is a trace identity of $(UT_2,t_{\alpha,0})$, say 
\begin{equation*}
\begin{split}
g(x_1,\dots,x_n,\text{Tr})
&=\sum_{I,J}\mu_{I,J}\,
\text{Tr}(x_{i_1}\cdots x_{i_s})x_{j_1}\cdots x_{j_{n-s}}\\ 
&+\sum_{L,M,k}\mu_{L,M,k}\,
x_{l_1}\cdots x_{l_r}[x_k,x_{m_1},\dots,x_{m_{n-r-1}}],
\end{split}
\end{equation*}
where $I=\{x_{i_1},\dots,x_{i_s}\}$, 
$J=\{x_{j_1},\dots,x_{j_{n-s}}\}$, 
$i_1<\dots<i_s$, $j_1<\dots<j_{n-s}$,
$L=\{x_{l_1},\dots,x_{l_r}\}$, 
$M=\{x_{m_1},\dots,x_{m_{n-r-1}}\}$, 
and $l_1<\dots<l_r$, $k>m_1<\dots<m_{n-r-1}$.

We aim to show that $g$ is the zero polynomial.

Suppose that, for some fixed  
$I=\{x_{i_1},\dots,x_{i_s}\}$ and 
$J=\{x_{j_1},\dots,x_{j_{n-s}}\}$, 
with $0<s<n$, 
one has that $\mu_{I,J}\neq 0$. 
We consider the following evaluation $\psi$:  
\[
x_{i_1}=\cdots=x_{i_s}=e_{11},\quad
x_{j_1}=\cdots=x_{j_{n-s}}=e_{22},\quad
\text{Tr}=t_{\alpha,0}.
\]

By using the orthogonality of $e_{11}$ and $e_{22}$, 
it follows that 
\[
\psi(g)=\mu_{I,J}\alpha e_{22}=0.
\]
It follows that $\mu_{I,J}=0$, a contradiction.

Hence, all the coefficients $\mu_{I,J}$ 
with $0<s<n$ are zero. Now, by considering the evaluation 
$x_1=\cdots=x_n=e_{11}$, we get
\[
\mu_{\emptyset,\{x_1,\dots,x_n\}}e_{11}
+\alpha\mu_{\{x_1,\dots,x_n\},\emptyset}(e_{11}+e_{22})
=0.
\]
Therefore, also the coefficients corresponding 
to $s=0$ and $s=n$ are zero.

As in the previous proof, the arguments used in the proof of 
\cite[Theorem 4.1.5]{GiambrunoZaicev} show that also all the 
coefficients $\mu_{L,M,k}$'s are zero. 
The claim is proved and, in particular,  
\[
\text{Id}^{\text{tr}}(UT_2,t_{\alpha,0})=I.
\]

At this point, the computation of the trace codimensions 
is identical to that made in Theorem \ref{UT2 alpha alpha}, 
being the bases in (\ref{generators set 0}) and 
(\ref{generators set 1}) the same. 
\end{proof}

It is useful to point out that Theorem \ref{th 7} would
be false if the commutator were replaced by the product
of $n+1$ commutators. Indeed, consider the trace identity
$(\Tr(x_1)-\alpha x_1)[x_2,x_3]$ of $(UT_2,t_{\alpha,0})$.
If this polynomial could be written as the sum of a
consequence of pure trace identities and a consequence of
$[x_1,x_2][x_3,x_4]$, it would also be a trace identity of
$(UT_2,t_{0,\alpha})$, since the two algebras satisfy the
same pure trace identities and the same ordinary identities.
However, the evaluation $x_1=x_2=e_{11}$, $x_3=e_{12}$
on the latter algebra yields $-\alpha e_{12}\neq 0$.

\smallskip

The analogue of Theorem \ref{trace alpha 0} can be proved similarly with the roles of $\alpha$ and $0$ interchanged.

\begin{teo}  \label{trace 0 alpha}
Let $\alpha\in F$, $\alpha \neq 0$. Then, the $T^{\tr}$-ideal of trace identities of 
    $(UT_2, t_{0,\alpha})$ is generated by the following trace polynomials: 
    \begin{itemize}
        \item[1)]  $[x_1,x_2][x_3,x_4]$,
        \item[2)] $\Tr(x_1)\Tr(x_2) -\alpha \Tr(x_1x_2)$,
        \item[3)] $[x_2,x_3](\Tr(x_1)-\alpha x_1).$
    \end{itemize}
    Furthermore, \[
    c_n^{\tr}(UT_2, t_{0,\alpha})= 2^n+ 2^{n-1}(n-2)+1.
    \]
\end{teo}

\smallskip

These last two theorems illustrate
Theorem \ref{trace parameters} in the case of the
antiisomorphic algebras $(UT_2,t_{\alpha,0})$ and
$(UT_2,t_{0,\alpha})$.

In fact, by Theorem \ref{trace alpha 0}, $(\Tr(x_1)-\alpha x_1)[x_2,x_3]\equiv 0$ on $(UT_2, t_{\alpha,0})$; but this polynomial does not vanish on $(UT_2, t_{0,\alpha})$: 
\[
(t_{0,\alpha}(e_{11})-\alpha e_{11})[e_{11},e_{12}]=-\alpha e_{12}\not =0.
\]

Analogously, by Theorem \ref{trace 0 alpha}, $[x_2,x_3](\Tr(x_1)-\alpha x_1)\equiv 0$ on $(UT_2, t_{0, \alpha})$; but this polynomial does not vanish on $(UT_2, t_{\alpha,0})$: 
\[
[e_{11},e_{12}] (t_{\alpha,0}(e_{22})-\alpha e_{22})=-\alpha e_{12}\not =0.
\]

\smallskip

In the following theorem, we shall use the notation introduced in \cite[Theorem 11]{IoppoloKoshlukovLaMattina2021}, where the authors proved that, for distinct non-zero $\alpha, \beta \in F$, 
\[
\Id^{\tr}(D_2,t_{\alpha,\beta})= \gptr{[x_1,x_2], f_4,f_5}.
\]
Here the trace polynomials $f_4$ and $f_5$ are the following: 
  \begin{equation*}
      \begin{split}
          \bullet \ f_4 = &-x_1 \operatorname{Tr}(x_2)\operatorname{Tr}(x_3) + (\alpha + \beta)x_1 \operatorname{Tr}(x_2 x_3) + x_3 \operatorname{Tr}(x_1)\operatorname{Tr}(x_2) \\
          &  - (\alpha + \beta)x_3 \operatorname{Tr}(x_1 x_2) - \operatorname{Tr}(x_1)\operatorname{Tr}(x_2 x_3) + \operatorname{Tr}(x_3)\operatorname{Tr}(x_1 x_2), \\        
  \bullet \ f_5 = & \ \operatorname{Tr}(x_1)\operatorname{Tr}(x_2)\operatorname{Tr}(x_3) - (\alpha \beta^2 + \alpha^2 \beta)x_1 x_2 x_3 \\
          & + \alpha \beta x_1 x_2 \operatorname{Tr}(x_3) + \alpha \beta x_1 x_3 \operatorname{Tr}(x_2) + \alpha \beta x_2 x_3 \operatorname{Tr}(x_1) \\
          &- (\alpha + \beta)x_1 \operatorname{Tr}(x_2)\operatorname{Tr}(x_3) + (\alpha^2 + \alpha \beta + \beta^2)x_1 \operatorname{Tr}(x_2 x_3) \\
          & - \alpha \beta x_2 \operatorname{Tr}(x_1 x_3) - \alpha \beta x_3 \operatorname{Tr}(x_1 x_2) + \alpha \beta \operatorname{Tr}(x_1 x_2 x_3) \\
          &- (\alpha + \beta)\operatorname{Tr}(x_1)\operatorname{Tr}(x_2 x_3).
      \end{split}
  \end{equation*}

\begin{teo}\label{trace al beta}
Let $\alpha,\beta$ be distinct non-zero scalars. Then, the 
$T^{\tr}$-ideal of trace identities of $(UT_2,t_{\alpha,\beta})$ 
is generated by the following trace polynomials: 
    \begin{itemize}
        \item[1)] $[x_1,x_2][x_3,x_4]$,
        \item[2)] $\Tr([x_1,x_2]x_3)$,
        \item[3)] $\Tr(x_1)[x_2,x_3]-\alpha x_1[x_2,x_3]
        -\beta[x_2,x_3]x_1$,
        \item[4)] $\beta f_4-f_5$, 
        \item[5)] $f_4+\alpha\beta[x_2,[x_1,x_3]]$.
    \end{itemize}
Furthermore, 
\[
c_n^{\tr}(UT_2,t_{\alpha,\beta})
=2^{n-1}(n-2)+2^{n+1}-n.
\]
\end{teo}
\begin{proof}
Let $I$ be the $T^{\tr}$-ideal generated by 
the above polynomials. Through direct calculations, we find 
that $I\subseteq \Id^{\tr}(UT_2, t_{\alpha,\beta})$.
Let us now attack the opposite inclusion. 

Our first goal is to prove that the following monomials span 
$MT_n$, modulo $MT_n\cap I$, for every $n\geq 1$:
\begin{equation} \label{generators set 2}
    \begin{split}
         &\Tr(x_{i_1} \cdots x_{i_s}) x_{j_1}\cdots x_{j_{n-s}},\\
         &\Tr(x_{h_1} \cdots x_{h_{v-1}}) \Tr(x_{h_v}) 
         x_{p_1}\cdots x_{p_{n-v}},\\
         &x_{l_1}\cdots x_{l_r} 
         [x_k,x_{m_1},\dots,x_{m_{n-r-1}}],
    \end{split}
\end{equation}
where we have that
\begin{itemize}
    \item[-] $i_1<\cdots<i_s$, $j_1<\cdots<j_{n-s}$, 
    $0\leq s\leq n$,
    \item[-] $h_1<\cdots<h_v$, $p_1<\cdots<p_{n-v}$, $v>1$,
    \item[-] $l_1<\cdots<l_r$, $k>m_1<\dots<m_{n-r-1}$, 
    $0\leq r\leq n-2$.
\end{itemize}
As in the previous theorems, for $s=0$ 
the trace factor is omitted.

By invoking $[x_1,x_2][x_3,x_4]$, we can assume that the 
variables outside traces are 
either ordered or of the type  
\[
x_{l_1}\dots x_{l_r}[x_k,x_{m_1},\dots,x_{m_{n-r-1}}],
\quad l_1<\dots<l_r,\quad k>m_1<\dots<m_{n-r-1}.
\]

Let us now analyze the pieces with trace. The identity 
$\operatorname{Tr}([x_1,x_2]x_3)$ says that we can order 
the variables inside traces.

According to the trace identity $\beta f_4-f_5$, we can 
assume that each monomial of $f$ contains at most two traces. 

The proof of \cite[Theorem 11]{IoppoloKoshlukovLaMattina2021} 
allows us to reduce (if the traces are exactly two) one of 
these traces to be a monomial of length 1 (that is, a variable) 
thanks to the identity
$f_4+\alpha\beta[x_2,[x_1,x_3]]$. The same proof says also 
something about the order of the variables in such monomials. 
In detail, we can assume that they are of the form: 
\[
\Tr(x_{h_1}\cdots x_{h_{v-1}})\Tr(x_{h_v})
x_{p_1}\dots x_{p_{n-v}},
\]
where $h_1<\cdots<h_v$, $p_1<\dots<p_{n-v}$.

Notice that these reductions from the 
diagonal case hold up to terms containing commutators, 
which can be dealt with as follows.

Finally, $\operatorname{Tr}(x_1)[x_2,x_3]
-\alpha x_1[x_2,x_3]-\beta[x_2,x_3]x_1$ allows us to 
consider only ordered variables in front of commutators.

Indeed, for ordinary monomials $M,u,v,w,z$, 
where $u$ and $z$ may be empty, we have
\[
\Tr(M)u[v,w]z\equiv
\alpha uM[v,w]z+\beta u[v,w]Mz\pmod{I}.
\]
By repeatedly applying this identity, we 
can eliminate all traces from monomials containing a 
commutator outside the traces. Commutators inside traces 
vanish modulo $I$ by identity $2)$ and the cyclicity of 
the trace. The resulting ordinary polynomials can then be reduced to linear 
combinations of monomials of the third type in 
(\ref{generators set 2}) by using identity $1)$.

All of this reasoning proves our first goal: the polynomials 
in (\ref{generators set 2}) generate $MT_n$ modulo 
$MT_n\cap I$.

\smallskip

Let us now prove that they are linearly independent. 

Assume that there exists a linear combination of monomials 
of the type in (\ref{generators set 2}), which is a trace 
identity of $(UT_2,t_{\alpha,\beta})$, say 
\begin{equation*}
\begin{split}
g(x_1,\dots,x_n,\text{Tr})
&=\sum_{I,J}\mu_{I,J}\,
\text{Tr}(x_{i_1}\cdots x_{i_s})x_{j_1}\cdots x_{j_{n-s}}\\ 
&+\sum_{N,P}\eta_{N,P}\,
\Tr(x_{h_1}\cdots x_{h_{v-1}})\Tr(x_{h_v})
x_{p_1}\cdots x_{p_{n-v}}\\
&+\sum_{L,M,k}\nu_{L,M,k}\,
x_{l_1}\cdots x_{l_r}[x_k,x_{m_1},\dots,x_{m_{n-r-1}}],
\end{split}
\end{equation*}
where $I=\{x_{i_1},\dots,x_{i_s}\}$, 
$J=\{x_{j_1},\dots,x_{j_{n-s}}\}$, 
$i_1<\dots<i_s$, $j_1<\dots<j_{n-s}$,
$N=\{x_{h_1},\dots,x_{h_v}\}$, 
$P=\{x_{p_1},\dots,x_{p_{n-v}}\}$, 
$h_1<\dots<h_v$, $p_1<\dots<p_{n-v}$,
$L=\{x_{l_1},\dots,x_{l_r}\}$, 
$M=\{x_{m_1},\dots,x_{m_{n-r-1}}\}$, 
and $l_1<\dots<l_r$, $k>m_1<\dots<m_{n-r-1}$.

Let us show that $g$ is the zero polynomial. 

Fix the evaluation in generic diagonal
matrices used in the proof of 
\cite[Theorem 11]{IoppoloKoshlukovLaMattina2021}. 
With the same proof (by using that 
commutators vanish on diagonal matrices, 
in the last sum), we can deduce that all coefficients of 
the first two summands are zero (including the coefficient corresponding 
to $s=0$). At this stage, once again we already know that 
the monomials in the last summand are linearly independent 
modulo $MT_n\cap\Id^{\tr}(UT_2,t_{\alpha,\beta})$ 
(see the previous proof). 

This proves the linear independence of 
the monomials in (\ref{generators set 2}) modulo the trace 
identities of $(UT_2,t_{\alpha,\beta})$. Consequently, 
$I=\Id^{\tr}(UT_2,t_{\alpha,\beta})$.

Let us now calculate the codimensions. By putting together 
the first part of the proof and again that of 
\cite[Theorem 11]{IoppoloKoshlukovLaMattina2021} 
(where the authors proved that the monomials of the first 
and second type (including the monomial 
corresponding to $s=0$) are $2^{n+1}-n-1$), 
we deduce that 
\[
c_n^{\tr}(UT_2,t_{\alpha,\beta})
=2^{n-1}(n-2)+ 1 +2^{n+1}-n-1.
\]
\end{proof}

Similarly, the generators above explicitly
distinguish the trace identities of $(UT_2,t_{\alpha,\beta})$
and $(UT_2,t_{\beta,\alpha})$. One easily notes that the evaluation $\bar x_1=e_{12}, \bar x_2=e_{22}, \bar x_3=e_{11}$ gives rise to a non-zero value of $\beta f_4-f_5$ in $(UT_{2}(F), t_{\beta,\alpha})$, as soon as $\alpha\not =\beta$ and $\alpha,\beta\not =0$. In detail, its evaluation is $\beta \alpha e_{12}(\alpha-\beta)$.

\smallskip

The last part of the paper is devoted to describing the pure trace 
identities and computing the pure trace codimensions of 
the same algebras considered above.

\begin{teo}
    $\Id^{\ptr}((UT_2, t_{0,0}))= \gpptr{ \Tr(x)}.$
    Moreover, for any $n\geq 1$,
    \[
    c_n^{\ptr}(UT_2, t_{0,0})= 0.
    \] 
\end{teo}

\begin{teo} 
Let $\alpha\in F$, $\alpha\neq 0$. Then
$\Id^{\ptr}(UT_2,t_{\alpha,0})$ is generated by the polynomial
$\Tr(x_1)\Tr(x_2)-\alpha\Tr(x_1x_2)$.
Furthermore,
\[
c_n^{\ptr}(UT_2,t_{\alpha,0})=1.
\]
\end{teo}
\begin{proof}
    By applying \cite[Lemma 8]{IoppoloKoshlukovLaMattina2022} and Corollary \ref{pure trace Dn UTn} to the trivial fact that $\Id^{\tr}(F,\alpha\operatorname{id}_F)=
\langle [x_1,x_2], \Tr(x_1)-\alpha x_1 \rangle_{T^{\tr}}$, one has that $\Id^{\ptr}(UT_2,t_{\alpha,0})$ is generated  by $\Tr(x_1)\Tr(x_2)-\alpha \Tr(x_1x_2)$ and $\Tr([x_1,x_2]x_3)$. The assertion of the theorem easily follows by noting that $\Tr([x_1,x_2]x_3)$ is a consequence of $\Tr(x_1)\Tr(x_2)-\alpha \Tr(x_1x_2)$.
\end{proof}

Note that, according to Corollary \ref{pure trace Dn UTn} and Equation (\ref{Dn permutation}), 
the algebras $(UT_2,t_{\alpha,0})$ and $(UT_2,t_{0,\alpha})$ 
satisfy the same pure trace identities and hence have the same 
pure trace codimensions.

\smallskip

The following results can be easily deduced by applying Corollary \ref{pure trace Dn UTn} to Section $6$ of \cite{GiambrunoIoppoloLaMattina2022}.

\begin{teo}
Let $\alpha \in F$, $\alpha \neq 0$. Then $\Id^{\ptr}(UT_2,t_{\alpha,\alpha})$ is generated by 
the following polynomials:
\[
\begin{aligned}
1) \ & \Tr(x_1[x_2, x_3]), \\
2) \ & \Tr(x_1)\Tr(x_2)\Tr(x_3) + \alpha^2 \Tr(x_1x_2x_3) + \alpha^2 \Tr(x_2x_1x_3) \\
& - \alpha \Tr(x_1x_2)\Tr(x_3) - \alpha \Tr(x_1x_3)\Tr(x_2) - \alpha \Tr(x_2x_3)\Tr(x_1).
\end{aligned}
\]

Moreover
\[
c^{\ptr}_n(UT_2, t_{\alpha,\alpha}) = 2^{n-1}.
\]
\end{teo}

In the following result take into account that the polynomials $f_4(x_1, x_2, x_3)$ and $f_5(x_1, x_2, x_3)$ are those defined before Theorem \ref{trace al beta}.

\begin{teo} 
Let $\alpha, \beta \in F$, $\alpha, \beta \neq 0$, $ \alpha \ne \beta$. Then $\Id^{\ptr}(UT_2,t_{\alpha,\beta})$ is generated by 
the following polynomials:
\begin{itemize}
    \item[1)] $\Tr(x_1[x_2, x_3])$,
    \item[2)] $\Tr(f_4 x_4)$,
    \item[3)] $\Tr(f_5 x_4)$.
\end{itemize}

Moreover
\[
c^{\ptr}_n(UT_2, t_{\alpha,\beta}) = 2^n - n.
\]
\end{teo}

The formulas above give $\exp^{\tr}(UT_2,t_{\alpha,\beta})=2$ 
for every pair $(\alpha,\beta)\in F^2$. The pure trace exponent is
\[
\exp^{\ptr}(UT_2,t_{\alpha,\beta})=
\begin{cases}
0 & \mbox{ if } \alpha=\beta=0,\\
1 & \text{ if exactly one of }\alpha,\beta\text{ is non-zero},\\
2 & \mbox{ if } \alpha\beta\neq 0.
\end{cases}
\]
These values can also be deduced from the algebraic
description of the exponents recalled in Section
\ref{preliminaries}.

\section*{\bf Declaration on the use of generative AI}

The results contained in the original manuscript
were obtained by the authors before, and independently of,
any use of AI tools. The manuscript was first submitted on
10 May 2025; that version was conceived and written entirely
by the authors, and all the computations it contained,
in particular the generators of the trace and pure trace
identities of $UT_2$ and the corresponding codimensions,
were carried out by hand, without any computer assistance.

Since the previous submissions did not lead to any referee
report, for the present version we used ChatGPT Pro (OpenAI)
and Claude (Anthropic) as critical readers of the manuscript.
The tools were asked to check the statements and the proofs,
to point out errors and inaccuracies, to verify some of the
computations by computer, and to suggest improvements to the
English and to the exposition.
The authors take full responsibility for
the verification of the mathematical arguments and for the
final content of the paper.

The main results of the original manuscript
have been retained:
the description of all the traces on $UT_n$, the comparison
between the pure trace identities of $UT_n$ and those of the
algebra of diagonal matrices, and the complete description
of the trace and pure trace identities of $UT_2$, for every
trace, with the corresponding codimensions and exponents.
The following changes and additions were
made with respect to the first version:

\begin{itemize}

\item[-] in some general statements of Sections~\ref{sec general}
and~\ref{sec weakly} (Theorems~\ref{thm sym}, \ref{degree n}
and~\ref{th 7}), a missing hypothesis was added or the
formulation was made more precise, and examples were included
showing that these statements cannot be extended further;

\item[-] the remark concerning isomorphisms
of trace algebras was strengthened into
Proposition~\ref{permutation not iso};

\item[-] Theorem~\ref{trace parameters},
establishing the incomparability of the $T^{\tr}$-ideals
associated with distinct traces on $UT_n$, was added by
generalizing to arbitrary $n$ a trace identity of $UT_2$
already established by the authors in the original manuscript
(see identity $3)$ in Theorem~\ref{trace al beta}).

\item[-] the definition of trace $T$-ideal was stated more
precisely, some details in the proofs of Section~\ref{sec UT2}
were completed, and some misprints were corrected;

\item[-] the English was revised throughout, including the
terminology, and the abstract and the introduction were rewritten with the
assistance of these tools.

\end{itemize}

\end{document}